\documentclass[11pt]{amsart}

\usepackage[a4paper,margin=28mm]{geometry}
\usepackage{amsmath,amssymb,amsthm}
\usepackage[colorlinks=true,linkcolor=blue,citecolor=blue,urlcolor=blue]{hyperref}

\newtheorem{thm}{Theorem}[section]
\newtheorem{lemma}[thm]{Lemma}

\theoremstyle{definition}

\theoremstyle{remark}
\newtheorem{rmk}[thm]{Remark}

\allowdisplaybreaks
\hypersetup{
  pdftitle={Duality of an infinite-dimensional diffusion with the Jack parameter}
}

\title[Duality for the z-measure diffusion]
{Duality of an infinite-dimensional diffusion\\ with the Jack parameter}

\author{Lingzi Zhou
}
\address{School of Mathematics and Physics, Xi’an Jiaotong-Liverpool University, Suzhou 215123, China}
\email{Lingzi.Zhou18@student.xjtlu.edu.cn
}

\author{Youzhou Zhou
}
\address{School of Mathematics and Physics, Xi’an Jiaotong-Liverpool University, Suzhou 215123, China}
\email{youzhou.zhou@xjtlu.edu.cn
}
\thanks{Supported by NSFC Grants 12471146}



\begin{document}

\begin{abstract}
We establish a duality for the infinite-dimensional diffusion with Jack
parameter $\vartheta>0$ constructed by Olshanski, under nondegenerate
admissibility assumptions. Its dual removes one box at a time according
to the canonical down transition on the Jack graph, with quadratic
size-dependent death rates. Combining this duality with the
Martin-boundary approximation gives a probabilistic derivation of the
positive mixture representation of the transition density, and establishes
the conjectured general-Jack duality in the $z$-measure setting.
We also prove a converse:
among probability measures with strictly positive Jack moments, the
prescribed global polynomial deletion recursion characterizes the
$z$-measures.

\end{abstract}

\maketitle

\section{Introduction}\label{sec:introduction}

Weighted Bratteli branching graphs provide a useful framework for
studying symmetric functions and their positive specializations.
Their vertices are integer partitions, usually represented by Young
diagrams. Write $\Gamma=\bigcup_{n\geq0}\Gamma_n$, where
\[
\Gamma_0=\{\varnothing\},\qquad
\Gamma_n=\left\{(\eta_1,\ldots,\eta_k):
  \eta_1\geq\cdots\geq\eta_k>0,\quad
  \sum_{i=1}^k\eta_i=n\right\},\quad n\geq1.
\]
For the bases considered here, the edges and their multiplicities are
determined by the Pieri rule. A normalized positive specialization
defines a nonnegative harmonic function on the corresponding graph.
The normalized nonnegative harmonic functions form a compact convex
set, and boundary representation expresses each of them as an integral
of extreme harmonic functions. Kerov's monograph~\cite{KerovBook}
provides background on this approach.

The Pieri rule for the Jack functions $\{P_\eta:\eta\in\Gamma\}$ defines
the Jack graph, with edge multiplicities
$\kappa_\vartheta(\zeta,\eta)$. Kerov, Okounkov and
Olshanski~\cite{KOO} identified its Martin boundary with the Thoma simplex
\[
\Omega=\left\{(\alpha,\beta):
\alpha_1\geq\alpha_2\geq\cdots\geq0,\quad
\beta_1\geq\beta_2\geq\cdots\geq0,\quad
\sum_i\alpha_i+\sum_j\beta_j\leq1\right\},
\]
equipped with the product topology. In the normalization used below,
the Martin kernel is the specialized Jack function $P_\eta^o$.
Their boundary theorem also describes how normalized Frobenius
coordinates of Young diagrams approach points of $\Omega$.

The $z$-measures arise in harmonic analysis on the infinite symmetric
group~\cite{KOV}. Their coherent systems on the Young and Jack graphs
are known as $z$-partition structures; the corresponding boundary
measures will be denoted by $M_{\vartheta,z,z'}$.
Partition structures were introduced by Kingman in population
genetics~\cite{Kingman1978}. They can also be viewed as normalized
nonnegative harmonic functions on the Kingman graph, whose edge
multiplicities come from monomial symmetric functions. The related
diffusion theory includes the infinitely-many-neutral-alleles model
of Ethier and Kurtz~\cite{EK} and Petrov's two-parameter
Poisson--Dirichlet diffusion, constructed from up--down chains
associated with the Ewens--Pitman partition structure~\cite{PetrovPD}.
Borodin and Olshanski~\cite{BO} constructed diffusions on the Thoma
simplex as limits of up--down chains associated with $z$-partition
structures in the Schur case $\vartheta=1$. Olshanski~\cite{Ol}
extended the construction to every $\vartheta>0$, obtaining Feller
diffusions with the corresponding $z$-measures as reversible
stationary laws. Throughout the direct part of this paper,
$\vartheta>0$ is the Jack parameter, $(z,z')$ is a nondegenerate
admissible pair, and $\theta=zz'/\vartheta>0$.

In the time normalization used here, put
\[
  \lambda_n=\frac{n(n-1+\theta)}{2},\qquad n\geq1.
\]
The diffusion spectrum is $\{0\}\cup\{-\lambda_n:n\geq2\}$;
see~\cite{Ol}. Korotkikh~\cite{Kor} obtained an explicit transition
kernel by an eigenfunction expansion and proved continuity of the
transition density in the parameter regimes considered there.
Zhou~\cite[Theorem 3.1]{Zhou} rewrote the density as a positive
mixture whose coefficients are the entrance probabilities of a
Kingman-type pure-death level process. To explain this representation,
Zhou~\cite[Theorem 4.1]{Zhou} established a partition-valued death
duality in the Schur case $\vartheta=1$ and conjectured its extension
to general $\vartheta>0$.

The purpose of the present paper is to establish this duality for every
$\vartheta>0$ under the stated nondegenerate admissibility assumptions.
The dual process $\mathcal D_t$ removes one box at a time. From a
partition of size $n\geq2$, it jumps at rate $\lambda_n$ and follows
the canonical down transition of the Jack graph. The one-box
partition is absorbing. The link function is
\[
 H(x,\eta)=F_\eta(x)
   =\frac{P_\eta^o(x)}{\int_\Omega P_\eta^o\,dM_{\vartheta,z,z'}},
\]
and the duality relation is
$\mathbb E_xH(Z_t,\eta)=\mathbb E_\eta H(x,\mathcal D_t)$.
It follows from the generator identity $AH(x,\eta)=LH(x,\eta)$,
where $A$ acts on the boundary variable and the down-chain generator
$L$ acts on the partition variable. Since only finitely many
partitions are reachable from a fixed initial diagram, the generator
identity yields semigroup duality by uniqueness for a finite system
of linear differential equations. The dual transition probabilities
and the boundary approximation then give the positive density mixture.

The generator calculation uses the classical Jack content eigenfunction
identity in the normalization made explicit by Cai and
Jing~\cite{CaiJing}. It also exhibits the Jack realization of the Kerov
structure studied by Petrov~\cite{PetrovKerov}. The Jack--Laguerre
theory of Desrosiers and Halln\"as~\cite{DH} and
Korotkikh~\cite{Kor} provides related algebraic and spectral background.
The lowering identity used here follows from the content eigenfunction
identity and the adjoint Pieri rule. We verify that its degree-corrected
form descends to the boundary quotient before normalizing the Jack
functions.

A useful comparison is the two-parameter Poisson--Dirichlet diffusion
on the Kingman simplex. Griffiths, Ruggiero, Span\`o and
Zhou~\cite{GRSZ} identified its partition-valued death dual and used it
to derive a transition mixture. Both models have the same quadratic
form of the size-dependent death rates, which explains the appearance
of the same mixture coefficients after the parameters are matched.
Their shape chains and link functions differ. For the
Poisson--Dirichlet diffusion, the additional parameter
$\alpha\in[0,1)$ enters the link functions rather than the death-chain
rates; here the Jack parameter $\vartheta>0$ also enters the shape
transitions. More recent work of Korotkikh~\cite{Kor2026} concerns
Dirichlet forms and entrance into the full-mass part of the Thoma
simplex in the Schur case.

Section~\ref{sec:framework} introduces the models and main results.
Section~\ref{sec:lowering} proves the duality and derives the
transition density from the dual process. Section~\ref{sec:rigidity}
proves the converse rigidity theorem: the prescribed global
polynomial deletion recursion determines the $z$-measure.

\section{Models and main results}\label{sec:framework}

\subsection{Jack functions and the boundary specialization}
Let $\Lambda=\mathbb C[p_1,p_2,\ldots]$ be the algebra of symmetric
functions, graded by $\deg p_k=k$. Here
$p_k(x)=\sum_{i\geq1}x_i^k$ is the $k$th power sum, and
$p_\eta=p_{\eta_1}\cdots p_{\eta_{\ell(\eta)}}$ for a partition
$\eta$ of length $\ell(\eta)$. The Jack scalar product is
\[
 \langle p_\rho,p_\sigma\rangle_\vartheta
 =\mathbf1_{\{\rho=\sigma\}}z_\rho\vartheta^{-\ell(\rho)},
 \qquad
 z_\rho=\prod_{r\geq1}r^{m_r(\rho)}m_r(\rho)!,
\]
where $m_r(\rho)$ is the multiplicity of $r$ in $\rho$.
Write $P_\lambda(\cdot;\vartheta)$ for the monic Jack function and set
\[
 b_\lambda=\langle P_\lambda,P_\lambda\rangle_\vartheta^{-1},
 \qquad Q_\lambda=b_\lambda P_\lambda.
\]
The monic functions $P_\lambda$ agree with the $J_\lambda$
normalization in the Pieri convention of~\cite{Zhou}.
Define the edge multiplicities, dimensions and skew dimensions by
\begin{align}
 p_1P_\zeta&=\sum_{\eta:\zeta\nearrow\eta}
      \kappa_\vartheta(\zeta,\eta)P_\eta,\label{eq:pieri}\\
 p_1^n&=\sum_{|\eta|=n}d_\vartheta(\eta)P_\eta,\qquad
 p_1^{m-n}P_\zeta
   =\sum_{|\eta|=m}d_\vartheta(\zeta,\eta)P_\eta
       \quad(|\zeta|=n).\label{eq:dimension}
\end{align}
Here $\zeta\nearrow\eta$ means that $\eta/\zeta$ is a single box.
We set $d_\vartheta(\varnothing)=1$. These dimensions satisfy
\[
 d_\vartheta(\eta)=\sum_{\zeta\nearrow\eta}
 d_\vartheta(\zeta)\kappa_\vartheta(\zeta,\eta).
\]

The specialization $\pi:f\mapsto f^o$ to $\Omega$ is determined by
\[
 p_1^o=1,\qquad
 p_k^o(\alpha,\beta)=\sum_i\alpha_i^k
       +(-\vartheta)^{k-1}\sum_j\beta_j^k\quad(k\geq2).
\]
Write $\Lambda^o=\mathbb R[p_2^o,p_3^o,\ldots]$ for the real
polynomial algebra on $\Omega$. Real operators on $\Lambda^o$ are
extended complex-linearly when applied to specializations of elements
of $\Lambda$.

\begin{lemma}[Faithfulness of the boundary specialization]\label{lem:faithful}
The map $\pi:\Lambda\to C(\Omega;\mathbb C)$ has kernel $(p_1-1)$.
For each $n\geq0$, its restriction to the homogeneous component
$\Lambda_n$ is injective. The real algebra $\Lambda^o$ is dense in
$C(\Omega;\mathbb R)$ in the uniform norm.
\end{lemma}
\begin{proof}
Fix $m\geq2$, set $\beta=0$, and allow
$\alpha_1>\cdots>\alpha_{m-1}>0$ with
$\sum_{j=1}^{m-1}\alpha_j<1$, all other coordinates being zero.
The Jacobian of $(p_2^o,\ldots,p_m^o)$ with respect to these
$m-1$ coordinates is
\[
 \det\bigl(k\alpha_j^{k-1}\bigr)_{
     \substack{2\leq k\leq m\\1\leq j\leq m-1}}
 =\left(\prod_{k=2}^m k\right)
   \left(\prod_{j=1}^{m-1}\alpha_j\right)
   \prod_{1\leq i<j\leq m-1}(\alpha_j-\alpha_i),
\]
which is nonzero. The inverse function theorem therefore implies that
$p_2^o,\ldots,p_m^o$ are algebraically independent. Since $m$ is
arbitrary, $\ker\pi=(p_1-1)$.
For a fixed weighted degree $n$, the monomials
\[
 p_1^{\,n-\sum_{k\geq2}km_k}\prod_{k\geq2}p_k^{m_k},
 \qquad \sum_{k\geq2}km_k\leq n,
\]
map to distinct monomials in the algebraically independent
$p_k^o$, $k\geq2$. This proves injectivity on $\Lambda_n$.

For $\omega=(\alpha,\beta)\in\Omega$, define the probability measure
\[
 \nu_\omega=\sum_i\alpha_i\delta_{\alpha_i}
   +\sum_j\beta_j\delta_{-\vartheta\beta_j}
   +\left(1-\sum_i\alpha_i-\sum_j\beta_j\right)\delta_0
\]
on the compact interval $[-\vartheta,1]$.
Its moment of order $r\geq1$ is $p_{r+1}^o(\omega)$.
Uniqueness in the compact moment problem shows that these moments
determine $\nu_\omega$. Each positive atom recovers the corresponding
$\alpha$-coordinate and its multiplicity; each negative atom similarly
recovers the $\beta$-coordinates. Thus the $p_k^o$ separate points of
$\Omega$. They are continuous: the tails after the first $N$ terms
are bounded by $(1+\vartheta^{k-1})(N+1)^{1-k}$ for $k\geq2$.
The real Stone--Weierstrass theorem now gives the density of
$\Lambda^o$ in $C(\Omega;\mathbb R)$.
\end{proof}

\subsection{Coherent systems and the diffusion}
The boundary representation theorem~\cite{KOO} states that every
normalized nonnegative harmonic function $\varphi$ on the Jack graph
has a unique representation
\[
 \varphi(\lambda)=\int_\Omega P_\lambda^o\,d\rho,
 \qquad \varphi(\varnothing)=1,
\]
for a probability measure $\rho$ on $\Omega$.
The associated coherent system is
$M_n^\rho(\lambda)=d_\vartheta(\lambda)\varphi(\lambda)$,
$\lambda\in\Gamma_n$. For a strictly positive harmonic function,
the down and up transition kernels are
\begin{align}
 p_\vartheta^\downarrow(\eta,\lambda)
   &=\frac{d_\vartheta(\lambda)\kappa_\vartheta(\lambda,\eta)}
           {d_\vartheta(\eta)},\label{eq:down-kernel}\\
 p_\varphi^\uparrow(\lambda,\eta)
   &=\kappa_\vartheta(\lambda,\eta)
       \frac{\varphi(\eta)}{\varphi(\lambda)}
     =\frac{M_{n+1}^\rho(\eta)}{M_n^\rho(\lambda)}
       p_\vartheta^\downarrow(\eta,\lambda),
       \qquad \lambda\nearrow\eta,\quad |\lambda|=n.
       \label{eq:up-kernel}
\end{align}
Both kernels have row sum one, by the dimension recursion and
harmonicity, respectively. Their composition gives the up--down kernel
\[
 T(\lambda,\lambda')=
   \sum_{\eta:\,\lambda\nearrow\eta,\,\lambda'\nearrow\eta}
   p_\varphi^\uparrow(\lambda,\eta)
   p_\vartheta^\downarrow(\eta,\lambda').
\]

For a box $\square=(i,j)$, set
$c_\vartheta(\square)=j-1-\vartheta(i-1)$.
We use nondegenerate admissible parameters in the sense
of~\cite[Proposition 5.3 and Definition 5.4]{Ol}; equivalently, the
parameters satisfy
\begin{equation}\label{eq:admissible}
\begin{gathered}
 zz'=\vartheta\theta>0,\qquad z+z'\in\mathbb R,\\
 (z+c_\vartheta(\square))(z'+c_\vartheta(\square))>0
       \quad\text{for every box }\square.
\end{gathered}
\end{equation}
Define
\[
 W_\eta=\prod_{\square\in\eta}
 (z+c_\vartheta(\square))(z'+c_\vartheta(\square)),
 \qquad W_\varnothing=1,\qquad
 W_{\eta/\zeta}=W_\eta/W_\zeta\quad(\zeta\subseteq\eta).
\]
For a single box $\eta/\zeta$,
$W_{\eta/\zeta}=(z+c_\vartheta(\eta/\zeta))
(z'+c_\vartheta(\eta/\zeta))$.
In the direct results and their proofs, we write
$\mu=M_{\vartheta,z,z'}$ for the boundary $z$-measure and $M_n$ for
its coherent system.

For this coherent system, an appropriate scaling of the up--down
chains yields a Feller diffusion $Y_t$; see
\cite[Theorems 9.6--9.10]{Ol}. Its generator, in Olshanski's original
time normalization, is $2A$, where
\begin{equation}\label{eq:generator}
\begin{aligned}
2A={}&\sum_{i,j\geq2}ij(p_{i+j-1}^o-p_i^op_j^o)
                 \partial_{p_i^o}\partial_{p_j^o}\\
&+\sum_{i\geq2}\left\{
 i[z+z'+(1-\vartheta)(i-1)]p_{i-1}^o
 -i(i-1+\theta)p_i^o\right\}\partial_{p_i^o}\\
&+\vartheta\sum_{i,j\geq1}(i+j+1)p_i^op_j^o
                 \partial_{p_{i+j+1}^o}.
\end{aligned}
\end{equation}
Every sum is finite on each polynomial.
We use the time change $Z_t=Y_{t/2}$, so that $Z_t$ has generator $A$
and reversible stationary law $\mu$. Its generator domain contains
$\Lambda^o$.
This is one half of the generator in~\cite{Ol,Kor}, and agrees with
the time convention of~\cite{Zhou,GRSZ}. The parameter denoted by
$\theta$ in~\cite{Ol,Kor,KOO} is our $\vartheta$, whereas our
$\theta=zz'/\vartheta$ governs the level death rates.
Macdonald's Jack parameter in this convention is $\vartheta^{-1}$.

The $Q$-moments of the $z$-measure are
\begin{equation}\label{eq:moment}
 q_\eta:=\int_\Omega Q_\eta^o\,d\mu
   =\frac{d_\vartheta(\eta)W_\eta}
          {n!(\theta)_n},\qquad |\eta|=n.
\end{equation}
This is equation (5) of the arXiv version~3 of~\cite{Kor}, after
the parameter translation above. Here $(a)_0=1$ and
$(a)_n=a(a+1)\cdots(a+n-1)$ for $n\geq1$.
Set $j_\eta(x)=d_\vartheta(\eta)P_\eta^o(x)$ and
\begin{equation}\label{eq:F}
\begin{aligned}
 M_n(\eta)&=\int_\Omega j_\eta\,d\mu,\\
 F_\eta(x)=H(x,\eta)
   &=\frac{j_\eta(x)}{M_n(\eta)}
    =\frac{P_\eta^o(x)}{\int_\Omega P_\eta^o\,d\mu}
    =\frac{Q_\eta^o(x)}{q_\eta}.
\end{aligned}
\end{equation}
In particular, $F_{(1)}=j_{(1)}=1$, and
$\sum_{|\eta|=n}j_\eta=1$.

\subsection{Duality and the density mixture}
\begin{thm}\label{thm:duality}
Let $Z_t$ be the $z$-measure diffusion with generator $A$ specified
by~\eqref{eq:generator}. For $n=|\eta|\geq2$,
\begin{equation}\label{eq:normalized-generator}
 AF_\eta(x)=\lambda_n\left(
   \sum_{\zeta\nearrow\eta}
      p_\vartheta^\downarrow(\eta,\zeta)F_\zeta(x)
      -F_\eta(x)\right).
\end{equation}
Let $\mathcal D_t$ be the chain on nonempty partitions with the
down probabilities~\eqref{eq:down-kernel}, total rate $\lambda_n$
at level $n\geq2$, and absorbing state $(1)$. Then, for every
nonempty finite partition $\eta$, $x\in\Omega$, and $t\geq0$,
\begin{equation}\label{eq:duality}
 \mathbb E_xH(\eta,Z_t)=\mathbb E_\eta H(x,\mathcal D_t).
\end{equation}
\end{thm}

The proof relies on the lowering identity
\begin{equation}\label{eq:raw-Q}
 A Q_\eta^o=-\lambda_nQ_\eta^o
    +\frac12\sum_{\zeta\nearrow\eta}
       \kappa_\vartheta(\zeta,\eta)W_{\eta/\zeta}Q_\zeta^o,
       \qquad |\eta|=n\geq1,
\end{equation}
which extends the Schur-case calculation to general $\vartheta>0$.
Its derivation is given in Section~\ref{sec:lowering}.
The explicit transition probabilities of $\mathcal D_t$, together
with~\eqref{eq:duality}, will yield the diffusion transition density.

Define the symmetric Markov kernel densities
\begin{equation}\label{eq:kernel}
 \mathcal K_n(x,y)=\sum_{|\zeta|=n}
      \frac{j_\zeta(x)j_\zeta(y)}{M_n(\zeta)},\qquad n\geq1.
\end{equation}
Their nonnegativity and $\sum_{|\zeta|=n}j_\zeta=1$ imply
$\int_\Omega\mathcal K_n(x,y)\,\mu(dy)=1$; also $\mathcal K_1=1$.

The level process $|\mathcal D_t|$ has an entrance from infinity,
since $\sum_{k=2}^\infty\lambda_k^{-1}<\infty$.
Write $a_n(t)$ for its entrance probabilities at $t>0$.
To compare with the usual death probabilities, let $d_n^\theta(t)$
be the entrance probabilities for the chain on
$\{0,1,2,\ldots\}$ with rate $\lambda_k$ at every $k\geq1$ and
absorption at $0$. Merging states $0$ and $1$ gives the level
process used here. Thus, in the notation of~\cite{Zhou},
\begin{equation}\label{eq:death-notation}
 a_1(t)=d_0^\theta(t)+d_1^\theta(t),\qquad
 a_n(t)=d_n^\theta(t)\quad(n\geq2).
\end{equation}

For the stronger assertion of a continuous, uniformly convergent
density series, consider the additional condition
\begin{equation}\label{eq:separation1}
\inf_{i,j\geq1}\min\left\{
|z+j-1-\vartheta(i-1)|,
|z'+j-1-\vartheta(i-1)|\right\}>0.
\end{equation}
It holds for nonreal conjugate pairs and for the rational-Jack
complementary series. It does not follow from nondegeneracy alone.

\begin{samepage}
\begin{thm}\label{thm:density}
For every $t>0$ and $x\in\Omega$, the diffusion transition measure is
\begin{equation}\label{eq:density}
 P_t(x,dy)=\left[a_1(t)+\sum_{n=2}^\infty
                         a_n(t)\mathcal K_n(x,y)\right]\mu(dy).
\end{equation}
The series converges in $L^1(\mu)$, uniformly in $x$ for fixed $t$.
Under the additional condition~\eqref{eq:separation1}, it also
converges uniformly on $[t_0,\infty)\times\Omega\times\Omega$ for
every $t_0>0$ and gives a continuous version of the density.
\end{thm}
\end{samepage}

\section{Proofs of the main results}\label{sec:lowering}

\subsection{Two commutators give the lowering identity}
Work in $\Lambda$ before setting $p_1=1$.
Write $\partial_i=\partial/\partial p_i$ and
$E=\sum_{i\geq1}ip_i\partial_i$. The Jack content operator is
\begin{equation}\label{eq:content-operator}
\begin{aligned}
B={}&\frac12\sum_{i,j\geq1}ij p_{i+j}\partial_i\partial_j
 +\frac{\vartheta}{2}\sum_{i,j\geq1}(i+j)p_ip_j\partial_{i+j}\\
&+\frac{1-\vartheta}{2}\sum_{i\geq1}i(i-1)p_i\partial_i.
\end{aligned}
\end{equation}
Its standard Jack eigenfunction identity is
\begin{equation}\label{eq:content-eigen}
BQ_\eta=C_\eta Q_\eta,\qquad
C_\eta=\sum_{\square\in\eta}c_\vartheta(\square).
\end{equation}
Indeed, Theorem~3.2 of \cite{CaiJing}, in arXiv version~2, gives this
after the substitution
$B=(\vartheta^2/2)D(\vartheta^{-1})-(1-\vartheta)E/2$.
Only the eigenfunction identity is used; the eigenvalues need not be distinct.

The adjoint of multiplication by $p_1$ is
$V=p_1^\perp=\vartheta^{-1}\partial_1$.
Taking adjoints in \eqref{eq:pieri}, with the dual bases $P$ and $Q$, gives
\begin{equation}\label{eq:adjoint-pieri}
VQ_\eta=\sum_{\zeta\nearrow\eta}
\kappa_\vartheta(\zeta,\eta)Q_\zeta.
\end{equation}
Use $[X,Y]=XY-YX$. To cover both the direct calculation and the
converse argument, define, for arbitrary $a,s\in\mathbb C$,
\begin{equation}\label{eq:R-commutator}
 R_{a,s}=aV+s[V,B]+[[V,B],B],\qquad R=R_{zz',z+z'}.
\end{equation}

\begin{lemma}\label{lem:lowering}
For every partition $\eta$ and every $a,s\in\mathbb C$,
\begin{equation}\label{eq:universal-lowering}
 R_{a,s}Q_\eta=\sum_{\zeta\nearrow\eta}
 \kappa_\vartheta(\zeta,\eta)
 \bigl[a+s\,c_\vartheta(\eta/\zeta)
             +c_\vartheta(\eta/\zeta)^2\bigr]Q_\zeta.
\end{equation}
Moreover,
\begin{equation}\label{eq:universal-commutator}
 [R_{a,s},p_1]=2E+a/\vartheta.
\end{equation}
In particular,
\begin{equation}\label{eq:lowering}
 RQ_\eta=\sum_{\zeta\nearrow\eta}
 \kappa_\vartheta(\zeta,\eta)W_{\eta/\zeta}Q_\zeta.
\end{equation}
\end{lemma}
\begin{proof}
On an edge $\zeta\nearrow\eta$,
$C_\eta-C_\zeta=c_\vartheta(\eta/\zeta)$.
Thus~\eqref{eq:content-eigen} and~\eqref{eq:adjoint-pieri} give
\[
 [V,B]Q_\eta=\sum_{\zeta\nearrow\eta}
 \kappa_\vartheta(\zeta,\eta)c_\vartheta(\eta/\zeta)Q_\zeta.
\]
The next commutator inserts $c_\vartheta(\eta/\zeta)^2$, proving
\eqref{eq:universal-lowering}. When $a=zz'$ and $s=z+z'$, the
quadratic factor becomes $(z+c)(z'+c)$, giving~\eqref{eq:lowering}.

To compute the commutator with $p_1$ and identify the diffusion,
first differentiate~\eqref{eq:content-operator}:
\[
 S:=[V,B]=\sum_{i\geq2}ip_{i-1}\partial_i.
\]
Using $Sp_1=0$, $Sp_i=ip_{i-1}$ for $i\geq2$, and
$[S,\partial_i]=-(i+1)\partial_{i+1}$ yields
\begin{equation}\label{eq:R}
\begin{aligned}
R_{a,s}={}&\frac a\vartheta\partial_1+
\sum_{i\geq2}i[s+(1-\vartheta)(i-1)]p_{i-1}\partial_i\\
&+\sum_{i,j\geq1}ij p_{i+j-1}\partial_i\partial_j
+\vartheta\sum_{i,j\geq1}(i+j+1)p_ip_j\partial_{i+j+1}.
\end{aligned}
\end{equation}
All sums are finite on each polynomial. Only the first and the
second-order terms contribute to $[R_{a,s},p_1]$, and their
contributions are $a/\vartheta$ and $2E$, respectively.
This proves~\eqref{eq:universal-commutator}.
\end{proof}

For $R=R_{zz',z+z'}$ and $\theta=zz'/\vartheta$, we obtain
\begin{equation}\label{eq:kerov-relations}
[R,p_1]=2E+\theta,\qquad
[2E+\theta,p_1]=2p_1,\qquad
[2E+\theta,R]=-2R.
\end{equation}
These are the Kerov commutation relations in the Jack realization;
see~\cite[Sections 3.1 and 9.4.1, Theorem 9.3]{PetrovKerov}.

\subsection{The quotient gives the diffusion generator}
\begin{lemma}\label{lem:quotient}
For every homogeneous $f\in\Lambda$ of degree $n$,
\begin{equation}\label{eq:quotient}
2Af^o=(Rf)^o-n(n-1+\theta)f^o.
\end{equation}
\end{lemma}
\begin{proof}
Set $T=R-E(E-1+\theta)$.
Since $[E(E-1+\theta),p_1]=p_1(2E+\theta)$,
\eqref{eq:kerov-relations} implies
\begin{equation}\label{eq:ideal}
T((p_1-1)f)=(p_1-1)\bigl(Tf-(2E+\theta)f\bigr).
\end{equation}
Hence $T$ induces an operator $T^o$ on $\Lambda/(p_1-1)$.
For representatives independent of $p_1$, specialize \eqref{eq:R} to
$a=zz'$ and $s=z+z'$, and use
\[
E(E-1+\theta)=
\sum_{i,j\geq1}ij p_ip_j\partial_i\partial_j
+\sum_{i\geq1}i(i-1+\theta)p_i\partial_i.
\]
The resulting coefficients are exactly those of $2A$ in
\eqref{eq:generator}. Thus $T^o=2A$, and $Ef=nf$ proves
\eqref{eq:quotient}.
\end{proof}

Applying the two lemmas to $Q_\eta$ proves \eqref{eq:raw-Q}.
The quadratic degree correction is essential: $R(p_1-1)=\theta$, so
$R$ alone does not descend to the quotient.
In the monic normalization, the corresponding identity is
\begin{equation}\label{eq:raw-P}
AP_\eta^o=-\lambda_nP_\eta^o+
\frac12\sum_{\zeta\nearrow\eta}
\kappa_\vartheta(\zeta,\eta)W_{\eta/\zeta}
\frac{b_\zeta}{b_\eta}P_\zeta^o.
\end{equation}

\subsection{Moment normalization and the finite backward equation}
\label{sec:normalization}
\begin{proof}[Proof of Theorem~\ref{thm:duality}]
Let $|\eta|=n$ and $\zeta\nearrow\eta$.
Since $W_\eta=W_\zeta W_{\eta/\zeta}$, the moment formula
\eqref{eq:moment} gives
\begin{equation}\label{eq:moment-cancellation}
\frac12\kappa_\vartheta(\zeta,\eta)W_{\eta/\zeta}
\frac{q_\zeta}{q_\eta}
=\frac{n(n-1+\theta)}2
\frac{d_\vartheta(\zeta)\kappa_\vartheta(\zeta,\eta)}{d_\vartheta(\eta)}
=\lambda_n p_\vartheta^\downarrow(\eta,\zeta).
\end{equation}
Dividing \eqref{eq:raw-Q} by $q_\eta$ proves
\eqref{eq:normalized-generator}.
The dimension recursion shows that the down probabilities sum to one.
Also $F_{(1)}=1$ and $AF_{(1)}=0$, so $(1)$ may be taken as absorbing.

Let $(P_t)_{t\geq0}$ denote the diffusion semigroup.
Fix a nonempty initial partition $\eta$ and put
$\mathcal S_\eta=\{\zeta\subseteq\eta:|\zeta|\geq1\}$.
This is a finite set closed under downward jumps.
If $L$ is the chain's generator matrix on $\mathcal S_\eta$, then
$u_\zeta(t)=P_tF_\zeta(x)$ satisfies
\[
u'(t)=Lu(t),\qquad u_\zeta(0)=F_\zeta(x).
\]
Indeed, every $F_\zeta$ is a bounded continuous polynomial in the
diffusion generator domain, so
$\frac{d}{dt}P_tF_\zeta=P_tAF_\zeta$.
The vector $v_\zeta(t)=\mathbb E_\zeta F_{\mathcal D_t}(x)$ satisfies the same
finite backward system and initial conditions. Uniqueness gives
$u=v$, proving \eqref{eq:duality}.
\end{proof}

\begin{rmk}\label{rmk:scope-of-duality}
The proof establishes duality directly from the content eigenfunction
identity and the $z$-measure moments. The functions $F_\eta$ over all
levels satisfy linear relations after $p_1=1$; no assertion of their
linear independence, or of uniqueness among all possible dual processes,
is needed.
\end{rmk}

\subsection{The finite dual transition probabilities}\label{sec:finite}

Let $a_{mn}(t)$ be the transition probabilities of the pure-death chain
on $\{1,2,\ldots\}$, absorbed at $1$, with rates $\lambda_k$ for $k\geq2$.
For $|\eta|=m$ and $|\zeta|=n\leq m$, define
\[
 H_\vartheta(\zeta,\eta)
   =\frac{d_\vartheta(\zeta)d_\vartheta(\zeta,\eta)}
          {d_\vartheta(\eta)}.
\]
Then
\begin{equation}\label{eq:finite-transition}
 \mathbb P_\eta(\mathcal D_t=\zeta)
     =a_{mn}(t)H_\vartheta(\zeta,\eta).
\end{equation}
Indeed, holding times depend only on the current level and can be taken
independent of the downward choices. Along a path from $\eta$ to $\zeta$
the dimension factors in the product of downward probabilities telescope.
Summing the remaining edge-weight products gives
$d_\vartheta(\zeta,\eta)$, proving the formula.

In particular, the law of $|\mathcal D_t|$ depends on $(z,z',\vartheta)$ only through
$\theta=zz'/\vartheta$. Changing the Jack parameter at fixed $\theta$
changes the shape chain but not the death-chain probabilities.

\subsection{Proof of Theorem~\ref{thm:density}}\label{sec:boundary}

\begin{proof}[Proof of Theorem~\ref{thm:density}]
We first record exactly the boundary input. Let $\iota_m$ be the
normalized modified-Frobenius embedding of diagrams of size $m$ into
$\Omega$. Thus its coordinates are
$(\eta_i-i+1/2)/m$ and $(\eta_i'-i+1/2)/m$ for diagonal indices $i$,
followed by zeros. The Martin-boundary theorem for the Jack graph
\cite[Corollary 7.1 and Theorem 8.1]{KOO} implies, for each fixed $\zeta$,
\begin{equation}\label{eq:uniform-Martin}
 \max_{|\eta|=m}
 \left|H_\vartheta(\zeta,\eta)-j_\zeta(\iota_m\eta)\right|
       \longrightarrow0.
\end{equation}
One can obtain precisely this uniform statement from the sequential
boundary theorem by compactness: otherwise choose diagrams with errors
bounded below and a convergent subsequence of their embeddings. The
Martin kernel along that subsequence converges to the corresponding Jack
function, a contradiction. The Frobenius convention in \cite{KOO}
differs by at most $1/(2m)$ in each coordinate, which has no effect on
this conclusion.

For any probability measure $\rho$ on $\Omega$, put
$M_m^\rho(\eta)=\int j_\eta\,d\rho$. Coherence gives
\[
 \sum_{|\eta|=m}M_m^\rho(\eta)H_\vartheta(\zeta,\eta)
   =\int j_\zeta\,d\rho.
\]
Using \eqref{eq:uniform-Martin} and the density of the span of the
$j_\zeta$ in $C(\Omega)$ (Lemma~\ref{lem:faithful}), we obtain
\begin{equation}\label{eq:sampling-limit}
 \sum_{|\eta|=m}M_m^\rho(\eta)\delta_{\iota_m\eta}
     \ \Longrightarrow\ \rho.
\end{equation}

For $|\zeta|=n\leq m$, define a probability measure
\begin{equation}\label{eq:posterior-discrete}
 B_{m,\zeta}
   =\frac1{M_n(\zeta)}\sum_{|\eta|=m}
       M_m(\eta)H_\vartheta(\zeta,\eta)\delta_{\iota_m\eta}.
\end{equation}
Its total mass is one by coherence. Equations
\eqref{eq:uniform-Martin}--\eqref{eq:sampling-limit}, applied to
$\rho=\mu$, imply
\begin{equation}\label{eq:posterior-limit}
 B_{m,\zeta}\ \Longrightarrow\
       \frac{j_\zeta(y)}{M_n(\zeta)}\mu(dy).
\end{equation}
In detail, test against $f\in C(\Omega)$, replace $H_\vartheta(\zeta,\eta)$
by $j_\zeta(\iota_m\eta)$ using the uniform error, and then use
\eqref{eq:sampling-limit} on the continuous function $fj_\zeta$.

Now use \eqref{eq:sampling-limit} for $\rho=P_t(x,\cdot)$:
\[
 \nu_m^{t,x}:=\sum_{|\eta|=m}(P_tj_\eta)(x)\delta_{\iota_m\eta}
        \ \Longrightarrow\ P_t(x,\cdot).
\]
Duality and \eqref{eq:finite-transition} give the exact finite identity
\begin{equation}\label{eq:finite-mixture}
 \nu_m^{t,x}
 =\sum_{n=1}^m a_{mn}(t)
               \sum_{|\zeta|=n}j_\zeta(x)B_{m,\zeta}.
\end{equation}
For clarity, this follows by substituting
\[
 (P_tj_\eta)(x)=M_m(\eta)
     \sum_{n=1}^m a_{mn}(t)\sum_{|\zeta|=n}
          H_\vartheta(\zeta,\eta)\frac{j_\zeta(x)}{M_n(\zeta)}
\]
and interchanging only finite sums.

It remains to justify the limit of the sum over $n$.
Construct all radial chains using independent holding times
$E_k\sim\operatorname{Exp}(\lambda_k)$, $k\geq2$.
The time to reach level $n$ from $m$ is
$\sum_{k=n+1}^mE_k$, and from infinity it is
$\sum_{k=n+1}^\infty E_k$.
Writing $T_m=\sum_{k=m+1}^{\infty}E_k$, this coupling gives
\[
N_t^{(m)}=N_{t+T_m}^{(\infty)}\leq N_t^{(\infty)}.
\]
Since $T_m\downarrow0$ almost surely and the entrance process is right
continuous at every positive time, $N_t^{(m)}\to N_t^{(\infty)}$
almost surely for fixed $t>0$.
Consequently $a_{mn}(t)\to a_n(t)$ and, for every integer $R$,
\begin{equation}\label{eq:tail}
 \sum_{n>R}a_{mn}(t)
       \leq\mathbb P(N_t^{(\infty)}>R)\longrightarrow0
              \quad(R\to\infty),
\end{equation}
uniformly in $m$.
Each $B_{m,\zeta}$ is a probability measure and
$\sum_{|\zeta|=n}j_\zeta(x)=1$, so the tail of
\eqref{eq:finite-mixture}, tested against $f$, is bounded by
$\|f\|_\infty$ times the left side of \eqref{eq:tail}.
Take $m\to\infty$ at finitely many levels using
\eqref{eq:posterior-limit}, and then take $R\to\infty$.
This proves \eqref{eq:density} as an equality of measures for every $x$.
Nonnegativity and normalization also give the exact $L^1$ tail bound
\[
 \int\sum_{n>R}a_n(t)\mathcal K_n(x,y)\,\mu(dy)
           =\sum_{n>R}a_n(t),
\]
which is independent of $x$.

Finally assume \eqref{eq:separation1}. There is an $\epsilon_0>0$ such that
$|z+c_\vartheta(\square)|$ and $|z'+c_\vartheta(\square)|$ are both
at least $\epsilon_0$ for every box. For nonreal conjugate parameters,
use their imaginary parts; in the complementary series use the positive
distance to the discrete content lattice. The hook formulas give
\[
 M_n(\eta)=\frac{n!W_\eta}{H_\eta H'_\eta(\theta)_n},\qquad
 H_\eta=\prod_{\square\in\eta}(a(\square)+1+\vartheta l(\square)),\quad
 H'_\eta=\prod_{\square\in\eta}(a(\square)+\vartheta(l(\square)+1)).
\]
Bounding each hook by $C(n+1)$ and $W_\eta$ below by $\epsilon_0^{2n}$
yields
\[
 \min_{|\eta|=n}M_n(\eta)\geq\exp[-C_1n\log(n+1)].
\]
Since each $j_\eta$ is nonnegative and their sum is one,
\[
 \|\mathcal K_n\|_\infty
       \leq\bigl(\min_{|\eta|=n}M_n(\eta)\bigr)^{-1}
       \leq\exp[C_1n\log(n+1)].
\]
On the other hand, with $H_{n-1}=\sum_{k=n}^\infty E_k$,
\begin{align*}
 a_n(t)&\leq\mathbb P(H_{n-1}>t)\\
 &\leq e^{-\lambda_nt/2}
    \prod_{k=n}^\infty\left(1-\frac{\lambda_n}{2\lambda_k}\right)^{-1}
 \leq\exp(-\lambda_nt/2+C_2n).
\end{align*}
For the last bound, use $-\log(1-u)\leq2u$ on $[0,1/2]$ and
$\lambda_n\sum_{k=n}^\infty\lambda_k^{-1}\leq C_2n$.
The quadratic decay in $n$ dominates $n\log n$, uniformly for $t\geq t_0$.
For $n\geq2$, $a_n(t)=\mathbb P(T_n\leq t)-\mathbb P(T_{n-1}\leq t)$,
where $T_n=\sum_{k=n+1}^{\infty}E_k$; also $a_1(t)=\mathbb P(T_1\leq t)$.
These functions are continuous, since each $T_n$ has a continuous
distribution. Hence the series of continuous kernels converges uniformly
as stated and defines a jointly continuous density.
\end{proof}

\section{The converse: duality characterizes
\texorpdfstring{$z$}{z}-measures}\label{sec:rigidity}

Let $\mu$ now be an arbitrary probability measure on $\Omega$ with
\begin{equation}\label{eq:strict-moments}
 \varphi(\eta)=\int_\Omega P_\eta^o\,d\mu>0
 \quad(\eta\in\Gamma),\qquad
 q_\eta=b_\eta\varphi(\eta),\qquad F_\eta=Q_\eta^o/q_\eta.
\end{equation}
By boundary representation, $\varphi$ is harmonic. We retain the fixed parameters $\vartheta>0$ and
$\theta>0$, and the same down kernel and rates as before.

\begin{thm}[Rigidity of the normalized deletion structure]\label{thm:rigidity}
Under \eqref{eq:strict-moments}, the following assertions are equivalent.
\begin{enumerate}
\renewcommand{\labelenumi}{(\roman{enumi})}
\item There exists a linear operator $A:\Lambda^o\to\Lambda^o$, with $A1=0$, for which
\eqref{eq:normalized-generator} holds for every diagram of size at least two as an identity on all
of $\Omega$.
\item There exist nondegenerate admissible parameters $z,z'$ with $zz'=\vartheta\theta$ such that
$\mu=M_{\vartheta,z,z'}$.
\item There exists a conservative Feller diffusion on $\Omega$, with $\Lambda^o$ in its generator
domain, which satisfies \eqref{eq:duality} for the functions in \eqref{eq:strict-moments} and the
prescribed down chain.
\end{enumerate}
When these conditions hold, $A$ is necessarily the polynomial operator \eqref{eq:generator}. The
unordered pair $\{z,z'\}$ is uniquely determined by $\mu$ and the fixed parameters. Neither
stationarity nor the second-order differential form of $A$ needs to be assumed in assertion
\textup{(i)}.
\end{thm}

The essential implication is (i)$\Rightarrow$(ii). We prove it in four steps. The first two steps
explain why the classification applies to a recursion initially specified only after specialization.

\subsection{Lifting the recursion and recovering the commutator}
Set
\begin{equation}\label{eq:W-from-moments}
 W_\eta=\frac{n!(\theta)_nq_\eta}{d_\vartheta(\eta)},
 \qquad n=|\eta|.
\end{equation}
Then $W_\eta>0$, $W_\varnothing=1$, and $W_{(1)}=\vartheta\theta$. There is no assumed product
representation for these numbers. Define an algebraic lowering operator by
\begin{equation}\label{eq:R-from-moments}
 RQ_\eta=\sum_{\zeta\nearrow\eta}
     \kappa_\vartheta(\zeta,\eta)\frac{W_\eta}{W_\zeta}Q_\zeta,
 \qquad R1=0.
\end{equation}

\begin{lemma}[Compatibility forces the Kerov relation]\label{lem:compatibility}
If assertion \textup{(i)} of Theorem~\ref{thm:rigidity} holds, then
\begin{equation}\label{eq:forced-commutator}
 [R,p_1]=2E+\theta.
\end{equation}
\end{lemma}
\begin{proof}
For $n\ge2$, multiplying the asserted recursion by $2q_\eta$ and using
\[
 \frac{W_\eta}{W_\zeta}
   =n(n-1+\theta)\frac{q_\eta}{q_\zeta}
                          \frac{d_\vartheta(\zeta)}{d_\vartheta(\eta)}
\]
gives $\pi TQ_\eta=2A\pi Q_\eta$ for $T=R-E(E-1+\theta)$. The same identity holds for $\varnothing$
and $(1)$: $T1=0$, and
\[
 TQ_{(1)}=\vartheta\theta(1-p_1),\qquad (Q_{(1)})^o=\vartheta.
\]
Hence $\pi T=2A\pi$ on the whole of $\Lambda$. In particular $T$ preserves $\ker\pi=(p_1-1)$.

For homogeneous $f\in\Lambda_n$, the relation $\pi(p_1f)=\pi f$ now implies
\[
 \pi\bigl([T,p_1]f\bigr)=0.
\]
As $[E(E-1+\theta),p_1]=p_1(2E+\theta)$, this becomes
\[
 \pi\bigl([R,p_1]f\bigr)=(2n+\theta)\pi f.
\]
Both $[R,p_1]f$ and $(2n+\theta)f$ belong to $\Lambda_n$. The fixed-degree injectivity in
Lemma~\ref{lem:faithful} therefore upgrades the specialized identity to the identity in $\Lambda_n$.
This proves \eqref{eq:forced-commutator} for every $n$.
\end{proof}

\subsection{The diamond relation forces a product over boxes}
Use the orthonormal Jack basis and its symmetric edge multiplicities
\begin{equation}\label{eq:symmetric-edges}
 \widehat Q_\eta=Q_\eta/\sqrt{b_\eta},\qquad
 k(\zeta,\eta)=\kappa_\vartheta(\zeta,\eta)
                      \sqrt{b_\zeta/b_\eta}>0.
\end{equation}
Then multiplication by $p_1$ and the unweighted lowering operator $V$ both use the coefficient $k$
in their respective directions. In this basis \eqref{eq:R-from-moments} reads
\[
 R\widehat Q_\eta
   =\sum_{\zeta\nearrow\eta}k(\zeta,\eta)
                              \frac{W_\eta}{W_\zeta}\widehat Q_\zeta.
\]

\begin{lemma}[Multiplicative diamonds]\label{lem:diamonds}
For every Young-lattice diamond
\[
 \xi\nearrow\eta\nearrow\nu,
 \qquad \xi\nearrow\rho\nearrow\nu,
 \qquad \eta\ne\rho,
\]
one has
\begin{equation}\label{eq:diamond}
 W_\nu W_\xi=W_\eta W_\rho.
\end{equation}
Consequently there is a positive function $w$ on individual boxes such that
\begin{equation}\label{eq:box-product}
 W_\eta=\prod_{\square\in\eta}w(\square).
\end{equation}
\end{lemma}
\begin{proof}
For distinct diagrams $\eta,\rho$ at the same level that form a diamond, their common predecessor
and successor are unique: they are the intersection $\xi$ and the union $\nu$. The coefficient of
$\widehat Q_\rho$ in $[R,p_1]\widehat Q_\eta$ is therefore
\[
 k(\eta,\nu)k(\rho,\nu)\frac{W_\nu}{W_\rho}
  -k(\xi,\eta)k(\xi,\rho)\frac{W_\eta}{W_\xi}.
\]
It is zero by \eqref{eq:forced-commutator}. Independently, the scalar commutator
$[V,p_1]=\vartheta^{-1}\operatorname{Id}$ gives the off-diagonal identity
\[
 k(\eta,\nu)k(\rho,\nu)
       =k(\xi,\eta)k(\xi,\rho)>0.
\]
Cancellation proves \eqref{eq:diamond}. Thus the diamond identity follows from the two actual
commutators, rather than from an assumed self-duality of the edges.

For completeness, fix a box $x=(i,j)$. Regard Young diagrams as finite order ideals in $\mathbb
N^2$, ordered coordinatewise. Whenever $x$ is addable to an ideal $I$, consider
$W_{I\cup\{x\}}/W_I$. The ideal $I$ contains all strict predecessors of $x$ and none of its
successors. Any extra boxes are incomparable with $x$. Remove a maximal such extra box $y$ and put
$I'=I\setminus\{y\}$. The four ideals $I'$, $I$, $I'\cup\{x\}$, and $I\cup\{x\}$ form a diamond.
Equation~\eqref{eq:diamond} shows that the ratio for adding $x$ is unchanged. Repeating the removal
reduces $I$ to the fixed ideal of strict predecessors of $x$. The ratio is therefore independent of
$I$; call it $w(x)$. It is positive. Multiplying these ratios along any path from $\varnothing$ to
$\eta$ proves \eqref{eq:box-product}.
\end{proof}

\subsection{Rows, columns, and rectangles determine the weights}
The following elementary classification is the part of the Kerov-operator classification needed
here. Its row--column--rectangle strategy agrees with \cite[Theorem 9.3]{PetrovKerov}; the proof is
included to display every dependence on the fixed graph and on the fixed rates.

\begin{lemma}[Quadratic content weights]\label{lem:classify}
Suppose a box function $w$ gives an operator
\[
 R_wQ_\eta=\sum_{\zeta\nearrow\eta}
        \kappa_\vartheta(\zeta,\eta)w(\eta/\zeta)Q_\zeta
\]
with $[R_w,p_1]=2E+\theta$. Then there is a unique $s\in\mathbb C$ such that
\begin{equation}\label{eq:classified-weight}
 w(i,j)=c_\vartheta(i,j)^2+s\,c_\vartheta(i,j)+\vartheta\theta.
\end{equation}
If $w$ is positive real-valued, then $s\in\mathbb R$.
\end{lemma}
\begin{proof}
In the basis \eqref{eq:symmetric-edges}, the diagonal part of the commutator is
\begin{equation}\label{eq:diagonal-comm}
 \sum_{\nu:\,\eta\nearrow\nu}k(\eta,\nu)^2w(\nu/\eta)
 -\sum_{\zeta\nearrow\eta}k(\zeta,\eta)^2w(\eta/\zeta)
       =2|\eta|+\theta.
\end{equation}
At $\eta=\varnothing$, $k(\varnothing,(1))^2=1/\vartheta$, so $w(1,1)=\vartheta\theta$. Define
\[
 a=\vartheta\theta,\qquad s=w(1,2)-a-1,
 \qquad w_*(i,j)=a+s\,c_\vartheta(i,j)+c_\vartheta(i,j)^2.
\]
The operator $R_{a,s}$ of Lemma~\ref{lem:lowering} has exactly the weights $w_*$ and satisfies the
same commutator. This is an algebraic fact valid for arbitrary $a,s$; it does not assume the
conclusion about $\mu$.

Put $\delta(i,j)=w(i,j)-w_*(i,j)$. Subtracting the two versions of \eqref{eq:diagonal-comm} gives
\begin{equation}\label{eq:delta-diagonal}
 \sum_{\nu:\,\eta\nearrow\nu}k(\eta,\nu)^2\delta(\nu/\eta)
 -\sum_{\zeta\nearrow\eta}k(\zeta,\eta)^2\delta(\eta/\zeta)=0.
\end{equation}
By construction, $\delta(1,1)=\delta(1,2)=0$. Apply \eqref{eq:delta-diagonal} to the one-box
diagram. Its two addable boxes are $(1,2)$ and $(2,1)$ and its removable box is $(1,1)$. Since all
edge squares are positive, $\delta(2,1)=0$.

Next use the single row $(m)$. Its addable boxes are $(1,m+1)$ and $(2,1)$ and its removable box is
$(1,m)$. Induction gives $\delta(1,j)=0$ for every $j$. Applying the same reasoning to the single
column $(1^m)$, whose addable boxes are $(1,2)$ and $(m+1,1)$, gives $\delta(i,1)=0$ for every $i$.

Finally let $\eta=(j^i)$ be the $i$-by-$j$ rectangle with $i,j\ge2$. Its only addable boxes are
$(1,j+1)$ and $(i+1,1)$, and its only removable box is $(i,j)$. The two addable terms in
\eqref{eq:delta-diagonal} vanish by the axis calculations. The coefficient of the removable term is
strictly positive, so $\delta(i,j)=0$. This proves \eqref{eq:classified-weight} everywhere. The
value of $w(1,2)$ determines $s$, and makes it real when $w$ is real.
\end{proof}

\subsection{Identification of the moments and completion of the theorem}
\begin{proof}[Proof of Theorem~\ref{thm:rigidity}]
Assume (i). Lemmas~\ref{lem:compatibility} and \ref{lem:diamonds} yield a positive box function $w$.
Lemma~\ref{lem:classify} identifies it as
\[
 w(\square)=\vartheta\theta+s\,c_\vartheta(\square)+c_\vartheta(\square)^2,
 \qquad s\in\mathbb R.
\]
Let $z,z'$ be the roots of $u^2-su+\vartheta\theta=0$. Then $z+z'=s$, $zz'=\vartheta\theta$, and
\[
 w(\square)=(z+c_\vartheta(\square))(z'+c_\vartheta(\square))>0.
\]
Thus the parameters are nondegenerate admissible in the sense of \eqref{eq:admissible}. From
\eqref{eq:W-from-moments} and \eqref{eq:box-product},
\begin{equation}\label{eq:forced-moments}
 q_\eta=\frac{d_\vartheta(\eta)}{n!(\theta)_n}
       \prod_{\square\in\eta}
        (z+c_\vartheta(\square))(z'+c_\vartheta(\square)).
\end{equation}
These are precisely the $Q$-moments of $M_{\vartheta,z,z'}$. Dividing by $b_\eta$ gives equality of
all $P$-moments. Boundary uniqueness, or Lemma~\ref{lem:faithful} and equality on a dense algebra,
identifies $\mu$ with that $z$-measure.

Moreover the lowering operator in \eqref{eq:R-from-moments} is now $R_{\vartheta\theta,s}$. Its
corrected quotient is \eqref{eq:generator} by Lemma~\ref{lem:quotient}; hence $A$ is the asserted
operator. Independently, uniqueness of $A$ follows because the $F_\eta$ span $\Lambda^o$. The value
of $s$ in Lemma~\ref{lem:classify} is uniquely determined by the moments, so the two roots are
unique up to interchange.

The implication (ii)$\Rightarrow$(iii) is Theorem~\ref{thm:duality} together with the cited analytic
existence theorem. To prove (iii)$\Rightarrow$(i), differentiate the duality identity at $t=0$. The
left derivative is the diffusion generator applied to $F_\eta$, because polynomials are in its
domain; the right derivative is the finite-state down generator. This gives
\eqref{eq:normalized-generator}. Its right side is polynomial, so the generator restricts to a
linear map on $\Lambda^o$ and annihilates constants. This completes all implications.
\end{proof}

\begin{rmk}[The hidden compatibility requirement]\label{rem:cross-level}
The specialized polynomials satisfy the cross-level identity
\[
 F_\zeta=\sum_{\eta:\,\zeta\nearrow\eta}
                    p_\varphi^\uparrow(\zeta,\eta)F_\eta.
\]
Here $p_\varphi^\uparrow$ is defined by~\eqref{eq:up-kernel}, with
$\varphi$ as in~\eqref{eq:strict-moments}. The identity follows from
the Pieri rule after $p_1=1$. Arbitrarily prescribing a down recursion on all $F_\eta$ need not
respect these identities. Lemma~\ref{lem:compatibility} is exactly the step that checks this
problem. The converse is not obtained simply by declaring the right side of
\eqref{eq:normalized-generator} to be a generator.
\end{rmk}

\section*{Statement on use of AI}

During the preparation of this manuscript, the authors used GPT-6 Pro to assist with algebraic calculations and reference verification, as well as to improve the clarity and language of the text. The authors carefully reviewed and verified all content and take full responsibility for the accuracy and originality of the manuscript.

\end{document}